\documentclass[11pt]{article}
\usepackage[a4paper,hmargin=26mm,top=24mm,bottom=24mm,
            nohead,footskip=29pt]{geometry}
\usepackage[T1]{fontenc}
\usepackage{lmodern,amsmath,amssymb,amsthm}
\usepackage{microtype,xcolor,titlesec}
\usepackage{hyperref}
\definecolor{ink}{HTML}{1B3851}
\definecolor{links}{HTML}{254E70}
\hypersetup{
  colorlinks,linkcolor=links,citecolor=links,urlcolor=links,
  bookmarksnumbered=true,bookmarksopen=true,bookmarksopenlevel=1,
  pdftitle={On r-Independent Sets in K(n:k)},
  pdfauthor={Huajun Zhang},
  pdfkeywords={Kneser graphs, odd graphs, r-independent sets, intersecting families, shifting, Erdos matching conjecture, Kneser hypergraphs},
  pdfsubject={Two conjectures for Kneser graphs and the extremal value and equality cases for r = 2 and n = 2k + 1}
}
\titleformat{\section}{\large\bfseries\color{ink}\nobreak}{\thesection}{0.75em}{}
\titlespacing*{\section}{0pt}{2.2ex plus .5ex minus .3ex}{1.1ex}
\newcommand{\proofcase}[2]{\par\medskip%
  \noindent\textbf{Case #1.}\enspace\(#2\).\enspace\ignorespaces}

\newtheorem{theorem}{Theorem}[section]
\newtheorem{lemma}[theorem]{Lemma}
\newtheorem{corollary}[theorem]{Corollary}

\theoremstyle{remark}
\newtheorem{remark}{Remark}[section]
\newcommand{\A}{\mathcal A}
\newcommand{\B}{\mathcal B}
\newcommand{\F}{\mathcal F}

\makeatletter
\renewcommand{\@maketitle}{%
  \vspace*{.5em}
  \begin{center}
    {\LARGE\bfseries\color{ink}\@title\par}
    \vspace{2ex}
    {\large\@author\par}
  \end{center}\vspace{.2ex}}
\makeatother
\title{On $r$-Independent Sets in $K_{n:k}$}
\author{Huajun Zhang\\[4pt]
{\small Department of Mathematics, Shaoxing University}\\
{\small Shaoxing 312000, P. R. China}\\
{\small huajunzhang@usx.edu.cn}}
\date{}
\begin{document}
\maketitle
\thispagestyle{plain}
\setlength{\abovedisplayskip}{8pt plus 2pt minus 3pt}
\setlength{\belowdisplayskip}{8pt plus 2pt minus 3pt}
\setlength{\abovedisplayshortskip}{3pt plus 2pt}
\setlength{\belowdisplayshortskip}{5pt plus 2pt minus 2pt}

\begin{abstract}
A vertex set of a graph $G$ is called an \emph{$r$-independent set}
if it is a union of $r$ independent sets. Let $\alpha_r(G)$ denote
the maximum size of such a set. In this paper, we study $\alpha_r(K_{n:k})$, where
the Kneser graph $K_{n:k}$ has the $k$-subsets of $[n]$ as vertices,
with two vertices adjacent if and only if they are disjoint.

Using opposite shifts and exchanges of generators, we prove that
\[
 \alpha_2(K_{2k+1:k})=\binom{2k+1}{k}-
 \begin{cases}
  \displaystyle\binom{k}{(k-1)/2}^{\!2}, & k\text{ odd},\\[5pt]
  \displaystyle\binom{k-1}{k/2-1}\binom{k+1}{k/2}, & k\text{ even}.
 \end{cases}
\]
{This answers a question of Bre\v{s}ar and Valencia-Pabon. Moreover, we
	characterize all maximum $2$-independent sets in $K_{2k+1:k}$ and propose two
	conjectures on $\alpha_r(K_{n:k})$ for $r\ge2$.}

\end{abstract}

\section{Introduction}\label{sec:intro}

For a positive integer $n$, let $[n]=\{1,\ldots,n\}$ and
$[i,j]=\{i,i+1,\ldots,j\}$ for $1<i<j\le n$. Let $\binom{X}{k}$ denote the
family of $k$-subsets of $X$. A family is \emph{$t$-intersecting} if any two
of its members share at least $t$ points; for $t=1$ we simply say
\emph{intersecting}.

For $n\ge2k$, the Erd\H{o}s--Ko--Rado theorem~\cite{EKR} states
that an intersecting family in $\binom{[n]}k$ has at most
$\binom{n-1}{k-1}$ members. A \emph{star}, the family of all $k$-sets
containing a fixed point, attains this bound.

Erd\H{o}s proposed two natural extensions of this problem.
The first, posed in~\cite[p.~93]{Erdos65}, asks for the maximum size $M(n,k,r)$ of a family
$\F\subseteq\binom{[n]}k$ with matching number $\nu(\F)\le r$,
where $\nu(\F)$ is the maximum number of pairwise disjoint members
of $\F$. For $n\ge(r+1)k$, the Erd\H{o}s
matching conjecture~\cite{Erdos65,FKmatch} asserts that
\[
 M(n,k,r)=\max\left\{\binom nk-\binom{n-r}k,\,
                         \binom{(r+1)k-1}k\right\}.
\]

The two terms give the sizes of the union of $r$ distinct stars and of the
family of all $k$-subsets of a fixed set of size $(r+1)k-1$, respectively.
For each fixed $k\ge3$, Chi, Sun and Wang~\cite{ChiSunWang} proved
the conjecture for all sufficiently large $r$ and all $n\ge(r+1)k$,
and characterized the extremal families. Iarovikova et al.~\cite{Iarovikova}
have announced a proof for all sufficiently large $n$, uniformly in
$k$ and $r$. Wen and Lv~\cite{WL} have announced a proof for all
sufficiently large $r$, including the equality cases.

The second problem, which we study here, asks how large the union of
$r$ intersecting families in $\binom{[n]}k$ can be.
Erd\H{o}s~\cite[p.~424]{Erdos73} raised this question and noted that
he and Hajnal had considered it in connection with Kneser's conjecture.

The \emph{Kneser graph} $K_{n:k}$ is the disjointness graph on
$\binom{[n]}k$, so its independent sets are precisely the intersecting
families. Following Bre\v{s}ar and Valencia-Pabon~\cite{BV}, we call
a union of $r$ independent sets in a graph $G$ an \emph{$r$-independent
set} and denote the maximum size of such a set by $\alpha_r(G)$.
Thus the second problem asks for $\alpha_r(K_{n:k})$.

The two problems coincide for $r=1$. In general, $\nu(\F)$ is the
clique number of $K_{n:k}[\F]$, while $\F$ is $r$-independent if
and only if $\chi(K_{n:k}[\F])\le r$~\cite{EL,IK}.
Let $\tau(\F)$ be the minimum size of a set meeting every member of
$\F$. Since $\tau(\F)\le r$ means that $r$ stars cover $\F$, we have
\[
  \tau(\F)\le r
  \quad\Longrightarrow\quad
  \chi(K_{n:k}[\F])\le r
  \quad\Longrightarrow\quad
  \nu(\F)\le r.
\]
Taking maximum sizes gives
\begin{equation}\label{eq:matching-sandwich}
  \binom nk-\binom{n-r}k
     \le \alpha_r(K_{n:k})\le M(n,k,r)
     \qquad(n\ge r).
\end{equation}
Whenever $r$ stars attain $M(n,k,r)$, they also attain
$\alpha_r(K_{n:k})$. For $k,r\ge2$, the second construction in
the matching conjecture cannot be covered by $r$ intersecting
families, since Lov\'asz's theorem~\cite{Lovasz} gives
$\chi(K_{(r+1)k-1:k})=(r-1)k+1>r$.

For $r=2$, F\"uredi~\cite{Furedi} proved that two stars are optimal
for $n>6k$, a bound that Frankl and F\"uredi~\cite[Theorem~2]{FF} improved to $n>(3+\sqrt5)k/2$.
Ellis and Lifshitz~\cite{EL} proved optimality of $r$ stars for fixed
$r\ge2$ and $n\ge2k+C_r k^{2/3}$. Allowing $r$ to grow, Inozemtsev and
Kupavskii~\cite{IK} proved the same for every $\varepsilon>0$ and
all sufficiently large $n$ with $n>(2+\varepsilon)k^2+r$.

For $k,r\ge2$ and $2k+r-1\le n<(r+1)k$, the entire family
$\binom{[n]}k$ has matching number at most $r$, yet
Lov\'asz's theorem gives $\chi(K_{n:k})=n-2k+2>r$. Thus the matching condition alone
does not force us to delete a single vertex.
How many vertices must one delete from $K_{n:k}$ to make it
$r$-colourable, and which sets of vertices achieve this minimum?

We solve this problem for $r=2$ and $n=2k+1$, the smallest $n$
for which $K_{n:k}$ is not bipartite. Erd\H{o}s~\cite[pp.~17--18]{Erdos}
asked whether the lower bound in \eqref{eq:matching-sandwich}
is sharp in this case.
Hilton's example~\cite[p.~424]{Erdos73} and the constructions of
Frankl and F\"uredi~\cite{FF} show that larger unions are possible.
Godsil and Royle~\cite[Lemma~9.7.1]{GR} obtained the upper bound
$\binom{2k}k+\binom{2k}{k-2}$, which gives $98$ for $K_{9:4}$,
while Tardif constructed a $2$-independent set of size $96$~\cite{GR,BV}.
Bre\v{s}ar and Valencia-Pabon~\cite[Problem~1]{BV} asked whether
three constructions of the same size are optimal for every $k\ge2$.
We answer their question affirmatively.

Let $n=2k+1$ and write $k=x+y$ with $1\le x\le k$. Put
$\ell=2y+1$, so the blocks $[\ell]$ and $[\ell+1,n]$ have sizes
$2y+1$ and $2x$, respectively.
For families on disjoint blocks, $\times$ denotes the family of
all unions of one member from each. Choose $\mathcal H$ by taking
one set from each complementary pair in $\binom{[\ell+1,n]}x$. Put
\[
 \mathcal I=\mathcal H\times\binom{[\ell]}y,\qquad
 \overline{\mathcal I}=
 \left(\binom{[\ell+1,n]}x\setminus\mathcal H\right)\times\binom{[\ell]}y.
\]
Define
\begin{equation}\label{eq:model}
 \A=\{K\in\tbinom{[n]}k:|K\cap[\ell+1,n]|>x\}\cup\mathcal I,
 \qquad
 \B=\{K\in\tbinom{[n]}k:|K\cap[\ell]|>y\}.
\end{equation}
We call $(\A,\B)$ a \emph{majority pair}, allowing a common
relabelling and interchange of the two families. The families are
disjoint and each is intersecting. Their union omits precisely
the $\tfrac12\binom{2x}x\binom{2y+1}y$ members of
$\overline{\mathcal I}$.

Our main result shows that every maximum $2$-independent set is the
union of a majority pair. The parameter $p$ denotes the size $2x$
of the even block.

\begin{theorem}\label{main}
  Let $\mathcal F$ be a $2$-independent set of $K_{2k+1:k}$, where $k\ge1$.
  Take $p=k+1$ if $k$ is odd and $p\in\{k,k+2\}$ if $k$ is even.
  Then
  \begin{align}
    |\mathcal F|
    &\le \binom{2k+1}{k}
      -\frac12\binom{p}{p/2}\binom{2k+1-p}{k-p/2}
      \label{eq:main}\\
    &=\binom{2k}{k-1}+\binom{2k-1}{k-1}
      +\sum_{i\ge p/2+1}\binom{p-1}{i}\binom{2k+1-p}{k-i}.
      \label{eq:sum}
  \end{align}
  Equality holds if and only if, for some allowed value of $p$,
  the omitted family $\binom{[2k+1]}{k}\setminus\mathcal F$ is
  isomorphic to a maximum intersecting family in
  \[
    \binom{[p]}{p/2}\times\binom{[p+1,2k+1]}{k-p/2}.
  \]
\end{theorem}

The first two terms in \eqref{eq:sum} count the union of two
distinct stars. For $k\ge3$, the complete intersection theorem
of Ahlswede and Khachatrian~\cite{AK} implies that the remaining
sum is the maximum size of a $3$-intersecting family in
$\binom{[2k]}k$. The combinatorial meaning of the additional term in the
extremal bound is explained in Remark~\ref{rem:three-intersecting}.

Theorem~\ref{main} also shows that every minimum vertex set
whose deletion makes $K_{2k+1:k}$ bipartite is independent.
We use the following consequence of the direct product
theorem~\cite{Zhang12} in Section~\ref{finish}.

\begin{corollary}\label{cor:product}
Let $X$ and $Y$ be disjoint sets of sizes $2x$ and $2y+1$,
respectively, where $x\ge1$ and $y\ge0$.
The maximum intersecting families in $\binom Xx\times\binom Yy$
are precisely the families $\mathcal H\times\binom Yy$, where
$\mathcal H$ consists of exactly one set from each complementary
pair in $\binom Xx$.
\end{corollary}

Theorem~\ref{main} is immediate for $k=1$. For $k=2$, every
intersecting family of edges of $K_5$ lies in a star or a triangle.
Two such families cover at most seven edges, with equality precisely
for a full star together with one edge from each complementary pair
on the remaining four vertices. This is \eqref{eq:model} with
$x=2$ and $y=0$. For the remainder of the proof of Theorem~\ref{main},
we assume that $k\ge3$ and $n=2k+1$.

Sections~\ref{normalization} and~\ref{supports} use opposite shifts
and exchanges of generators to reduce the problem to disjoint
supports. In Section~\ref{finish} we optimize the block sizes and
reverse the reductions to characterize all extremal families.
Section~\ref{sec:more-colours} returns to the matching problem
and presents two conjectures for general $r$.

\section{Opposite shifts and complementary traces}\label{normalization}

We write $E+i=E\cup\{i\}$,
$E-i=E\setminus\{i\}$, and $E+J=E\cup J$ for disjoint $E,J$.

We use the shifts of Erd\H{o}s, Ko and Rado~\cite{EKR}
(see also Frankl~\cite{frankl87}). For a family $\mathcal C$ and
distinct $i,j\in[n]$, set
\[
 s_{ij}(C)=
 \begin{cases}
 C-j+i, & j\in C,\ i\notin C,\ C-j+i\notin\mathcal C,\\
 C,     & \text{otherwise},
 \end{cases}
 \qquad
 s_{ij}(\mathcal C)=\{s_{ij}(C):C\in\mathcal C\}.
\]
A shift preserves cardinality and the $t$-intersection property.
It is a \emph{left shift} if $i<j$ and a \emph{right shift} if $i>j$.
A family $\mathcal C\subseteq\binom{[n]}k$ is called
\emph{left-compressed} if $s_{ij}(\mathcal C)=\mathcal C$ for every
$i<j$, and \emph{right-compressed} if $s_{ij}(\mathcal C)=\mathcal C$
for every $i>j$. More generally, for $U\subseteq[n]$, the family
$\mathcal C$ is left-compressed (right-compressed) in $U$ if the same
identity holds for every $i<j$ (respectively, $i>j$) with $i,j\in U$.

To maximize the union of two intersecting families, we shift them in
opposite directions.

\begin{lemma}\label{abs}
For $\A,\B\subseteq\binom{[n]}k$ and distinct $i,j\in[n]$,
\[
 |s_{ij}(\A)\cup s_{ji}(\B)|\ge|\A\cup\B|.
\]
\end{lemma}

\begin{proof}
Both shifts fix the sets containing both or neither of $i,j$.
For each $D\in\binom{[n]\setminus\{i,j\}}{k-1}$, consider the pair
$\{D+i,D+j\}$. If each family meets the pair, the shifted union
contains both $D+i$ and $D+j$. If at most one family meets the pair,
its contribution to the union is unchanged. Summing over the pairs
proves the inequality.
\end{proof}
We call an ordered pair $(\A,\B)$ \emph{admissible} if $\A$ and
$\B$ are maximal intersecting families in $\binom{[n]}k$ and
$\A\cup\B$ is a maximum $2$-independent set of $K_{n:k}$, that is,
$|\A\cup\B|=\alpha_2(K_{n:k})$. Here maximality is with respect
to inclusion. We call the pair \emph{oppositely compressed} if
$\A$ is left-compressed and $\B$ is right-compressed.

Every maximum $2$-independent set can be written as the union
of two maximal intersecting families. By Lemma~\ref{abs}, we may
obtain an oppositely compressed admissible pair by repeatedly
applying opposite shifts as in~\cite{FF} and extending each family
to maximality whenever necessary.

Before studying such pairs further, we explain why the gain over
the union of two distinct stars in \eqref{eq:sum} equals the
maximum size of a $3$-intersecting family in $\binom{[2k]}k$.
\begin{remark}\label{rem:three-intersecting}
	Let $\mathcal S$ be the star at $1$ and put $X=[2,2k+1]$.
	To add an intersecting family $\mathcal H\subseteq\binom Xk$ to
$\mathcal S$ while preserving intersection, we must remove
\[
 N(\mathcal H)=\{F\in\mathcal S:F\cap H=\varnothing
                      \text{ for some }H\in\mathcal H\}.
\]
Suppose we can transfer $N(\mathcal H)$ to a maximum intersecting
family $\mathcal G$ in $\binom Xk$ while preserving intersection.
Then the two families
\[
 \A=(\mathcal S\setminus N(\mathcal H))\cup\mathcal H,
 \qquad
 \B=\mathcal G\cup N(\mathcal H)
\]
are both intersecting. They are disjoint, since each $H\in\mathcal H$
misses a member of $N(\mathcal H)$ and hence cannot belong to
$\mathcal G$. Thus
\[
 |\A\cup\B|=\binom{2k}{k-1}+\binom{2k-1}{k-1}+|\mathcal H|,
\]
so the gain over two stars is exactly $|\mathcal H|$.

Such a choice of $\mathcal G$ is possible if and only if $\mathcal H$
is $3$-intersecting. Indeed, $\mathcal G$ must contain exactly one
member of each complementary pair in $\binom Xk$. For every
$F\in N(\mathcal H)$, it must therefore contain every $k$-set in $X$
extending $F-1$, since the complement of any such set misses $F$.
These choices are compatible precisely when the sets $F-1$ are
pairwise intersecting, as two $(k-1)$-sets in $X$ extend to
complementary $k$-sets if and only if they are disjoint.
We may then choose either member of each remaining pair.

Now the sets $F-1$ are precisely the $(k-1)$-subsets of the
complements $X\setminus H$, $H\in\mathcal H$. Since
$|(X\setminus H)\cap(X\setminus H')|=|H\cap H'|$, deleting one
point from each complement always leaves a common point if and
only if $|H\cap H'|\ge3$.

By the complete intersection theorem~\cite{AK}, the largest possible
gain in this construction is the last sum in \eqref{eq:sum}.
For any $p$ allowed by Theorem~\ref{main}, it is attained by taking
\[
\mathcal H=\{H\in\tbinom Xk:|H\cap[2,p]|>p/2\},
\qquad
\mathcal G=\{G\in\tbinom Xk:|G\cap[2,p]|<p/2\}.
\]
Indeed, $|[2,p]|=p-1$, so $\mathcal G$ contains exactly one member
of each complementary pair, and $|(X\setminus H)\cap[2,p]|\le p/2-2$
ensures that all the required extensions belong to $\mathcal G$.
\end{remark}

In any oppositely compressed pair with maximum union,
\begin{equation}\label{eq:common-points}
 C\in\A\cap\B\quad\Longrightarrow\quad \{1,n\}\subseteq C.
\end{equation}
Indeed, if $n\notin C$, then $[2k]\setminus C$
is disjoint from $C$ and hence lies outside $\A\cup\B$.
Every $k$-set disjoint from $[2k]\setminus C$ is either $C$ or is
obtained from $C$ by replacing a point with $n$, so it belongs
to $\B$ by right-compression. Thus $[2k]\setminus C$ meets every
member of $\A\setminus\B$. Adding it to $\A\setminus\B$ while keeping
$\B$ fixed enlarges the union, a contradiction. Reversing the order
and interchanging the families gives $1\in C$.

We now use compression to locate the coordinates that determine each
family. The \emph{trace} of $K$ on $I\subseteq[n]$ is $K\cap I$,
and $\mathcal C|_I=\{K\cap I:K\in\mathcal C\}$. We call $I$ a
\emph{support} of $\mathcal C\subseteq\binom{[n]}k$ if
\begin{equation}\label{eq:rep}
 K\in\mathcal C\quad\Longleftrightarrow\quad
 K\cap I\in\mathcal C|_I
 \qquad\bigl(K\in\tbinom{[n]}k\bigr).
\end{equation}
If $[a]$ supports a left-compressed intersecting family $\mathcal C$,
every $k$-set containing a trace in $\mathcal C|_{[a]}$ belongs to
$\mathcal C$. Indeed, starting with a member having that trace,
shift tail points into the additional points of $[a]$, then apply
\eqref{eq:rep}. Two disjoint traces could therefore be extended to
disjoint members of $\mathcal C$, since $n\ge2k$. Thus
$\mathcal C|_{[a]}$ is intersecting. Conversely, if $\mathcal C$
is maximal intersecting and $\mathcal C|_{[a]}$ is intersecting,
all $k$-sets with a trace in $\mathcal C|_{[a]}$ form an intersecting
extension of $\mathcal C$. Maximality then gives \eqref{eq:rep}.

For either family in a pair with maximum union, every $k$-set
outside the family that meets all its members belongs to the other
family. Such sets therefore meet pairwise, so the maximal intersecting
extension is unique. Since shifts and permutations preserve inclusion
and cardinality, those fixing the family also fix its extension.
In particular, the extension preserves all supports and the direction
of compression.

For each admissible pair $(\A,\B)$ such that $\A$ is
left-compressed and $\B$ is right-compressed, let $\ell$ be
the least integer for which $[\ell]$ supports $\A$ and
$\rho$ the greatest integer for which $[\rho+1,n]$ supports $\B$.

\begin{lemma}\label{supp:lem:basic}
Every oppositely compressed admissible pair $(\A,\B)$ satisfies
$\ell\le2k-1$ and $\rho\ge2$. If $|\A|+|\B|$ is maximum among all
such pairs, then $\ell<2k-1$ and $\rho>2$.
\end{lemma}

\begin{proof}
By the support criterion, $\A|_{[\ell]}$ is intersecting whereas
$\A|_{[\ell-1]}$ is not. Hence some $A,B\in\A$ satisfy
$A\cap B\cap[\ell]=\{\ell\}$. If a point of $[\ell-1]$ were missing
from $A\cup B$, shifting $\ell$ in $A$ to that point would produce
a trace disjoint from $B\cap[\ell]$. Thus $[\ell]\subseteq A\cup B$.
Since $|A\cup B|\le2k-1$, it follows that $\ell\le2k-1$.

For the strict left bound, it suffices to maximize $|\A|+|\B|$
among oppositely compressed admissible pairs with $\B$ fixed.
Suppose that $\ell=2k-1$. Then $A\cup B=[\ell]$ and
$A\cap B=\{\ell\}$. Write $A=U+\ell$ and $B=W+\ell$, where $U,W$
partition $[\ell-1]$ into two $(k-1)$-sets, labelled so that
$1\notin W$. The only member of $\A$ disjoint from $W$ is $U+\ell$.
Indeed, such a member must contain $\ell$ to meet $W+\ell$, and if
it missed $u\in U$, shifting $\ell$ to $u$ would give a member
disjoint from $W+\ell$. Likewise, the only member of $\A$ disjoint
from $U$ is $W+\ell$.

We claim that $W+(n-1)\notin\B$. Otherwise right-compression gives
$W+n\in\B$, so $U+n$ and $U+(n-1)$ both lie outside $\B$.
Both also lie outside $\A$, being disjoint from $W+\ell$.
Replacing $W+\ell$ by these two sets would therefore preserve
intersection and strictly enlarge the union.

Now put
\[
 \A'=\bigl(\A\setminus\{U+\ell\}\bigr)\cup\{W+(n-1),\,W+n\}.
\]
Every retained member meets $W$, so $\A'$ is intersecting.
Both new sets lie outside $\A$, and $W+(n-1)$ also lies outside $\B$.
Thus $|\A'\cup\B|\ge|\A\cup\B|$, with equality since the union
is maximum. Left-compress $\A'$ while keeping $\B$ fixed.
Since $\B$ is right-compressed, Lemma~\ref{abs} shows that the union
remains maximum. The maximal intersecting extension $\A''$ of the
resulting family is still left-compressed. Thus $(\A'',\B)$ is an
oppositely compressed admissible pair with
\[
 |\A''|+|\B|\ge|\A'|+|\B|=|\A|+|\B|+1,
\]
contrary to our choice. Reversing the order and interchanging the
families gives $n-\rho\le2k-1$, with strict inequality when the sum
is maximized with $\A$ fixed.
\end{proof}

We maximize $|\A|+|\B|$ only to obtain $\ell<2k-1$ and $\rho>2$.
Subsequent replacements need not preserve this maximum.

For any oppositely compressed admissible pair, write
\[
 \Omega(\A)=\A|_{[\ell]}\subseteq\binom{[\ell]}{\le k},
 \qquad
 \Omega(\B)=\B|_{[\rho+1,n]}\subseteq\binom{[\rho+1,n]}{\le k}.
\]
By the support criterion, both trace families are intersecting and
increasing up to rank $k$. For $E\subseteq[\ell]$, write
\[
 \mathcal D(E)=\{K\in\tbinom{[n]}k:K\cap[\ell]=E\},
 \qquad
 \overline{\mathcal D}(E)=\mathcal D([\ell]\setminus E).
\]
We call $K\cap[\ell+1,n]$ the \emph{tail} of $K$. Counting tails gives
\[
 |\mathcal D(E)|=\binom{n-\ell}{k-|E|},
 \qquad
 |\overline{\mathcal D}(E)|=\binom{n-\ell}{k-\ell+|E|}.
\]

\begin{lemma}\label{lem:duality}
Let $E\subseteq[\ell]$ and put $F=[\ell]\setminus E$.
If $|E|,|F|\le k$, then exactly one of $E$ and $F$ belongs to $\Omega(\A)$.
\end{lemma}

\begin{proof}
Both $E$ and $F$ occur as traces of $k$-sets, since
$0\le k-|E|=k-\ell+|F|\le2k-\ell<n-\ell$ and similarly for $F$.
They cannot both belong to $\Omega(\A)$, which is intersecting.
If $E\notin\Omega(\A)$, choose $K\in\mathcal D(E)$. By maximality
of $\A$, some $A\in\A$ is disjoint from $K$. Then
$A\cap[\ell]\subseteq F$, so increasingness gives $F\in\Omega(\A)$.
\end{proof}

Reflection gives the same complementary-trace property for $\Omega(\B)$.
The proof applies to any larger initial or final interval supporting
the corresponding family, since minimality of the support was not used.
In what follows, $\Omega(\A)$ and $\Omega(\B)$ denote the actual
traces of the $k$-sets in the two families.

To locate $\B\setminus\A$, take $K\in\B\setminus\A$ and put
$E=[\ell]\setminus K$. Then $K\in\overline{\mathcal D}(E)$ and
$[\ell]\setminus E\notin\Omega(\A)$. If $|E|\le k$,
Lemma~\ref{lem:duality} gives $E\in\Omega(\A)$. Otherwise
$E=[n]\setminus K$, since $E\subseteq[n]\setminus K$ and $n-k=k+1$.
In this case $\overline{\mathcal D}(E)=\{K\}$. Thus
\[
\B\setminus\A
\subseteq
\bigsqcup_{E\in\Omega(\A)\,\cup\,\binom{[\ell]}{k+1}}
\overline{\mathcal D}(E).
\]
In particular, when $\ell\le k$, this reduces to
\[
\B\setminus\A
\subseteq
\bigsqcup_{E\in\Omega(\A)}\overline{\mathcal D}(E).
\]

When $\ell>k$, the extra rank is necessary. By compression,
$[k]\in\A$ and $[k+2,n]\in\B$. These sets are disjoint, so
$[k+2,n]\in\B\setminus\A$, and its complementary index is $[k+1]$.

We classify each nonempty complementary fibre according to how
many of its members belong to $\B$. Write
\[
 \widehat{\mathcal D}(E)=\{K\in\overline{\mathcal D}(E):n\in K\}
 \qquad(E\subseteq[\ell]).
\]
For $E\in\Omega(\A)$, the \emph{full}, \emph{partial}, and
\emph{empty} sections of $\B$ are indexed, respectively, by
\begin{equation}\label{eq:typeone-rank}
 \begin{aligned}
 \Omega^0(\A)
 &=\{E\in\Omega(\A):\varnothing\ne\overline{\mathcal D}(E)
                         \subseteq\B\},\\
 \Omega^1(\A)
 &=\{E\in\Omega(\A):0<|\overline{\mathcal D}(E)\cap\B|
                         <|\overline{\mathcal D}(E)|\},\\
 \Omega^2(\A)
 &=\{E\in\Omega(\A):\overline{\mathcal D}(E)\ne\varnothing,\
                         \overline{\mathcal D}(E)\cap\B=\varnothing\}.
 \end{aligned}
\end{equation}
For $a\in\{0,1,2\}$, write
$\Omega_j^a(\A)=\{E\in\Omega^a(\A):|E|=j\}$.

The following observation allows us to count members of
$\B\setminus\A$ one pair of tails at a time. For $k$-sets
$K=P+T$ and $L=Q+T'$
outside $\A$, with $P,Q\subseteq[\ell]$ and
$T,T'\subseteq[\ell+1,n]$, we have
\begin{equation}\label{supp:eq:edges}
  K\cap L=\emptyset
  \quad\Longleftrightarrow\quad
  P\cap Q=\emptyset,\quad |P\cup Q|=\ell-1,\quad
  T'=[\ell+1,n]\setminus T.
\end{equation}

Indeed, since $n=2k+1$, two disjoint $k$-sets miss exactly one point
of $[n]$. If this point were outside $[\ell]$, then $P$ and $Q$ would
partition $[\ell]$ and, by Lemma~\ref{lem:duality}, $\Omega(\A)$
would contain exactly one of them, contradicting $K,L\notin\A$.
The converse follows from the disjointness of the traces and of the
tails. In particular, two $k$-sets outside $\A$ whose tails belong
to different pairs $\{T,[\ell+1,n]\setminus T\}$ always meet.
On each such pair, $\B\setminus\A$ must therefore be a largest
intersecting family among the $k$-sets outside $\A$ with those tails.
Otherwise we could replace its members on that pair, retain
$\B\setminus\A$ on all other pairs, and enlarge the union with $\A$.

This observation lets us normalize the partial fibres while
preserving the size of the union. A family is \emph{uniform on an
interval} if every permutation of that interval fixing the other
points preserves the family. Set $s=\min\{\ell,\rho\}$, so that $[s]$
lies outside the support $[\rho+1,n]$ of $\B$.

\begin{lemma}\label{norm:lem:canonical}
  For any oppositely compressed admissible pair $(\A,\B)$ there
  exist a right-compressed intersecting family $\B'$ supported on
  $[s+1,n]$ and a left-compressed intersecting family $\A'$ supported
  on $[\ell]$ such that
  \[
  |\A\cup\B'|=|\A'\cup\B'|=|\A\cup\B|.
  \]
  Write $\Omega(\A')=\A'|_{[\ell]}$ and $\Omega(\B')=\B'|_{[s+1,n]}$.
  For every $Z\subseteq[s+1,\ell]$ and every
  $0\le j\le k-|Z|$, the following statements hold.
  \begin{enumerate}
    \renewcommand{\labelenumi}{\textup{(\roman{enumi})}}
    \item If membership of $D+Z$ in $\Omega(\A')$ depends on the
    choice of $D\in\binom{[s]}{j}$, then $2j=s$, and
    \[
    D+Z\in\Omega(\A')
    \quad\Longleftrightarrow\quad 1\in D.
    \]

    \item If membership of $Z+T$ in $\Omega(\B')$ depends on the
    choice of $T\in\binom{[\ell+1,n]}{j}$, then $2j=n-\ell$, and
    \[
    Z+T\in\Omega(\B')
    \quad\Longleftrightarrow\quad n\in T.
    \]
  \end{enumerate}
  In particular, $\A'$ is uniform on $[2,s]$ and on $[\ell+1,n]$,
  while $\B'$ is uniform on $[s]$ and on $[\ell+1,n-1]$.
\end{lemma}

\begin{proof} Keep $\A$ fixed. For each $E\subseteq[\ell]$ with
	$\overline{\mathcal D}(E)\ne\varnothing$, consider the section
	$\B\cap\overline{\mathcal D}(E)$. If this section is full or empty,
	leave it unchanged in $\B'$. Otherwise, put
\begin{equation}\label{eq:first-normalization}
 \overline{\mathcal D}(E)\cap\B'=
 \begin{cases}
 \varnothing,                & 2|E|<\ell+1,\\
 \widehat{\mathcal D}(E),    & 2|E|=\ell+1,\\
 \overline{\mathcal D}(E),   & 2|E|>\ell+1.
 \end{cases}
\end{equation}
Every tail in $\overline{\mathcal D}(E)$ has size $k-\ell+|E|$.
Since $n=2k+1$, this size equals $(n-\ell)/2$ precisely when
$2|E|=\ell+1$. Thus an originally partial section becomes empty
below the middle tail layer and full above it. In the middle layer
it consists of the members containing $n$.

To see that $\B'$ is intersecting, suppose two of its members are
disjoint. If both come from originally partial sections, their
tails have size at least $(n-\ell)/2$. Disjointness forces equality
for both, but then both contain $n$. Hence one comes from a full
section. Choose a member of $\B$ in the other section. Its trace
is disjoint from the trace of the full section, and the two tail
sizes sum to at most $n-\ell$. The full section therefore contains
a member disjoint from the chosen one, contradicting intersection in $\B$.

We next compare $\B'\setminus\A$ and $\B\setminus\A$ on a pair of
complementary tails. Let $T$ be the smaller tail, taking the one
avoiding $n$ in case of equality. With tail $T$, $\B'$ takes exactly
the originally full sections. With tail $[\ell+1,n]\setminus T$,
it takes exactly the originally nonempty sections. By right-compression
of $\B$, fullness is detected by the first $|T|$ tail points, and
nonemptiness on the other side by the last $n-\ell-|T|$ tail points.
These two representative tails are complementary. A permutation of
$[\ell+1,n]$ taking the first to $T$ also takes the second to
$[\ell+1,n]\setminus T$ and preserves $\A$. It therefore takes
$\B\setminus\A$ on the representative pair to $\B'\setminus\A$
on the given pair. By \eqref{supp:eq:edges}, $\B\setminus\A$ is a
largest intersecting choice on each pair. The permutation preserves
this maximum, so $\B'\setminus\A$ and $\B\setminus\A$ have the same
size on the given pair. Summing gives
\begin{equation}\label{eq:first-union}
 |\A\cup\B'|=|\A|+|\B'\setminus\A|
            =|\A|+|\B\setminus\A|=|\A\cup\B|.
\end{equation}

The construction also preserves right-compression. Within the tail,
each new section is empty, full, or consists of the sets containing
$n$. A right shift within $[\ell]$ can only enlarge the original
tail section, and the replacements for empty, partial, and full
sections of a fixed rank are nested in that order. For a shift from
$[\ell]$ into the tail, an originally full section gives a full
section at the next rank by right-compression of $\B$. An originally
partial section that contributes to $\B'$ gives a nonempty section
there, now strictly above the middle rank, which the rule fills.

Permuting $[s]$ preserves $\B$ and the tail of every $k$-set, hence
also $\B'$. Thus $[s+1,n]$ supports $\B'$. For fixed $Z$ and $j$
as in \textup{(ii)}, either no trace $Z+T$ with $|T|=j$ can be
completed, or all can be completed using the same $k-|Z|-j$ points
of $[s]$. In the latter case all completions so chosen belong to one
fibre. Its description above gives \textup{(ii)}.

To justify the reflected step, take two complementary subsets of $[s+1,n]$ that occur as
traces of $k$-sets. Replacing their tails by the representatives
used above preserves their sizes and their parts in $[s+1,\ell]$.
The resulting subsets are still complementary, also upon restriction
to $[\rho+1,n]$. By the reflected form of Lemma~\ref{lem:duality},
exactly one of these restricted traces belongs to $\Omega(\B)$.
The representative tests therefore put exactly one of the original
traces in $\Omega(\B')$.

With $\B'$ fixed, we may now reflect the argument. Indeed, the
proof of \eqref{supp:eq:edges} uses only the support and the
complementary-trace property of the fixed family, both of which
we have just verified for $\B'$. In particular, this step does
not require $\B'$ to be maximal. On reversing the order, the fixed
support has length $n-s$, so the tail on which we normalize
$\A$ is $[s]$ in the original order.
This gives an intersecting left-compressed family $\A'$ supported on
$[\ell]$, with \textup{(i)} and
$|\A'\cup\B'|=|\A\cup\B'|$. The reflected representative tests
also preserve the conclusion of Lemma~\ref{lem:duality} for
$\Omega(\A')$. The two support conditions and \textup{(i)}--\textup{(ii)}
give the stated uniformities.
\end{proof}

When $\ell>\rho$, we have $s=\rho$. In this case we can extend $\A'$ and
$\B'$ in turn to maximal intersecting families without losing either
normalization rule or enlarging either supporting interval.
By left-compression, a $k$-set $K$ belongs to the maximal intersecting
extension of $\A'$ if and only if deleting the largest point from
$[n]\setminus K$ leaves a set outside $\A'$. For fixed $Z$ and $j$ in
Lemma~\ref{norm:lem:canonical}\textup{(i)}, use the same tail to
complete all feasible traces $D+Z$. If the deleted point lies outside
$[\rho]$, it is independent of $D$. The test then replaces $D$ by
$[\rho]\setminus D$ and reverses the decision. On the middle layer,
$|[\rho]\setminus D|=|D|=\rho/2$ and $1\notin[\rho]\setminus D$ if and only if
$1\in D$, so the normalization rule is preserved. If the deleted
point lies in $[\rho]$, the tested $k$-set lies in $[\rho]$, where
membership is constant since $2k>\rho$. Reflection proves the assertion
for $\B'$ since $n-\ell<2k$.

\section{Endpoint generators and disjoint supports}\label{supports}

Fix a maximal left-compressed intersecting family $\A$ with least
initial support $[\ell]$, where $2\le\ell<2k-1$. Let $\B$ be a
right-compressed intersecting family such that $|\A\cup\B|$ is
maximum and, for every $E\subseteq[\ell]$, the section
$\overline{\mathcal D}(E)\cap\B$, if partial, satisfies
\eqref{eq:first-normalization}. This condition holds
after normalizing $\B$ alone with $\A$ fixed. It also holds after both normalizations
and maximal extensions in the overlap case if the endpoints are
unchanged. In the next five lemmas the types of the fibres refer
to this pair.

We extend $\mathcal D$, $\overline{\mathcal D}$ and
$\widehat{\mathcal D}$ to families of indices by taking unions.
By \eqref{eq:first-normalization}, for $E\in\Omega^1(\A)$ we have
\[
  2|E|=\ell+1,\qquad
  \overline{\mathcal D}(E)\cap\B=\widehat{\mathcal D}(E).
\]
The definitions for the right support are obtained by reversing the
order and interchanging the two families.

\begin{lemma}\label{lem:two-intersection-types}
The family $\Omega^0(\A)$ is $2$-intersecting, and $\Omega^0(\A)$
and $\Omega^1(\A)$ are cross-$2$-intersecting. Conversely, a union
of full fibres and partial fibres of the above form is intersecting
if the full indices are $2$-intersecting and the full and partial
indices are cross-$2$-intersecting.
\end{lemma}

\begin{proof}
Let $E\in\Omega^0(\A)$ and $F\in\Omega^0(\A)\cup\Omega^1(\A)$.
They meet since $\Omega(\A)$ is intersecting. If $E\cap F=\{x\}$,
take $K\in\B\cap\overline{\mathcal D}(F)$. Since $E\cup F\subseteq[\ell]$
and $|E\cap F|=1$, we have $|E|+|F|\le\ell+1$.
The set $[n]\setminus K$ contains $k+1-|F|\ge k-\ell+|E|$
points of $[\ell+1,n]$. Choose $k-\ell+|E|$ of these points to
complete $[\ell]\setminus E$ to a member of the full fibre
$\overline{\mathcal D}(E)$. Since $F-x\subseteq[\ell]\setminus E$,
we may right-shift the excess trace points into the remaining
tail positions outside $K$. This gives $[n]\setminus(K+x)\in\B$,
contradicting intersection with $K$.

Conversely, disjoint $k$-sets miss only one point of $[n]$, so
their complementary indices meet in at most one point. Under the
stated conditions both sets would belong to partial fibres and
hence contain $n$.
\end{proof}

A set $E\subseteq[\ell]$ of size at most $k$ generates $\A$ if
every $k$-set containing $E$ belongs to $\A$. Let $g(\A)$ consist
of the inclusion-minimal such sets. If $E\in g(\A)$, $i<j$,
$j\in E$ and $i\notin E$, then $F\subseteq E-j+i$ for some
$F\in g(\A)$, since $E-j+i$ generates $\A$ by left-compression.
For $1\le j\le k$, put
\[
 g^*(\A)=\{E\in g(\A):\ell\in E\},\quad
 g_j^*(\A)=g^*(\A)\cap\binom{[\ell]}j,\quad
 g_j^{*\prime}(\A)=\{E-\ell:E\in g_j^*(\A)\}.
\]
We use the following properties of generators
(cf.~\cite{AK,ZW25}). We include the details to account for
the requirement that a trace admit a $k$-set completion.

\begin{lemma}\label{supp:lem:critical}
Let $g_j^*(\A)\ne\emptyset$. For every $E\in g_j^*(\A)$ we have
$\ell+1-k\le j\le k$ and
$([\ell]\setminus E)+\ell\in g_{\ell+1-j}^*(\A)$. In particular,
$|g_j^*(\A)|=|g_{\ell+1-j}^*(\A)|$.
If $2j\ne\ell+1$, then
\[
 \bigl(\A\setminus\mathcal D(g_{\ell+1-j}^*(\A))\bigr)
 \cup\mathcal D(g_j^{*\prime}(\A))
\]
is intersecting.
\end{lemma}

\begin{proof}
Write $E=S+\ell$. By left-compression $S+x$ generates $\A$
for every $x\in[\ell]\setminus S$. By minimality some $k$-set
outside $\A$ contains $S$, so its trace must be exactly $S$.
Hence $k-j+1\le n-\ell$, or $j\ge\ell-k$. If $j=\ell-k$, any trace in $\Omega(\A)$
disjoint from $S$ misses some $x\in[\ell]\setminus S$, since
$|S|+k=\ell-1$. This contradicts intersection with $S+x$,
which is a feasible trace. Hence every member of $\A$ meets $S$,
so the missing $k$-set containing $S$ could be added to $\A$,
contrary to maximality. This proves the claimed range.

Whenever both traces are feasible, we have
\begin{equation}\label{eq:deleted-endpoint}
 S+\ell\in g^*(\A)
 \quad\Longleftrightarrow\quad
 S\notin\Omega(\A),\quad S+\ell\in\Omega(\A)
 \qquad(S\subseteq[\ell-1]).
\end{equation}
Indeed, every feasible trace in $\Omega(\A)$ generates $\A$.
A proper generator contained in $S+\ell$ either lies in $S$ or
can be shifted into $S$, which proves the reverse implication.
Applying Lemma~\ref{lem:duality} to $S$ and $S+\ell$ shows that
$[\ell-1]\setminus S$ satisfies the same test. All four traces
are feasible by the rank bounds.

For the exchange, any old trace disjoint from $S$ is contained in
$[\ell]\setminus S$, itself a minimal generator. Thus it must be
that generator, whose fibre is deleted. If two inserted traces
$S,T\in g_j^{*\prime}(\A)$ were disjoint, then
$S\subseteq[\ell-1]\setminus T$. Both sides become minimal
generators on adjoining $\ell$, so equality holds and
$2j=\ell+1$, a contradiction.
\end{proof}

Since $\ell\ge2$, the singleton $\{\ell\}$ cannot generate $\A$
by left-compression and intersection. In particular, the mate of
$E\in g^*(\A)$ has size at least two, so $[\ell]\setminus E\ne\emptyset$.

\begin{lemma}\label{supp:lem:forced}
For every $j$ with $g_j^*(\A)\ne\emptyset$,
\[
 g_j^*(\A)\subseteq
 \begin{cases}
  \Omega^0(\A),&2j>\ell+1,\\
  \Omega^1(\A),&2j=\ell+1,\\
  \Omega^2(\A),&2j<\ell+1.
 \end{cases}
\]
\end{lemma}

\begin{proof}
Take $E\in g_j^*(\A)$ with $2j\ge\ell+1$. If $E$ has type $2$,
replace $\mathcal D(E)$ in $\A$ by $\overline{\mathcal D}(E)$.
All new members contain the nonempty set $[\ell]\setminus E$,
and the only old trace disjoint from this set is $E$, by minimality.
All additions lie outside $\A\cup\B$. The union therefore gains at least
\[
 \binom{n-\ell}{k-j+1}-\binom{n-\ell}{k-j}>0,
\]
since $2(k-j+1)\le n-\ell$. Thus $E$ has type $0$ or $1$.
Its mate $([\ell]\setminus E)+\ell$ meets it only in $\ell$.
If $2j>\ell+1$, then $E$ has type $0$ and the mate has type $2$
by Lemma~\ref{lem:two-intersection-types}. If $2j=\ell+1$, the same
argument excludes type $2$ for both, so both have type $1$.
\end{proof}

For $1\le j\le k$, put
\[
 \Omega_j^*(\A)=\{E\in\Omega_j^0(\A):\ell\in E,\ E-\ell\notin\Omega^0(\A)\},
 \qquad
 \Omega_j^{*\prime}(\A)=\{E-\ell:E\in\Omega_j^*(\A)\}.
\]

\begin{lemma}\label{supp:lem:boundary}
Let $E\in\Omega_j^*(\A)$ and $F\in\Omega^0(\A)\cup\Omega^1(\A)$.
If $|(E-\ell)\cap F|\le1$, then
\[
 \ell\in F,\qquad |E\cap F|=2,\qquad E\cup F=[\ell],
 \qquad |F|=\ell+2-j.
\]
Moreover, $F-\ell\notin\Omega^0(\A)\cup\Omega^1(\A)$.
In particular, if $F$ has type $0$, then $F\in\Omega_{\ell+2-j}^*(\A)$.
\end{lemma}

\begin{proof}
Lemma~\ref{lem:two-intersection-types} gives the first two assertions.
If $x\in[\ell]\setminus(E\cup F)$, then $E-\ell+x$ has type $0$
by left-compression of $\A$ and right-compression of $\B$.
It meets $F$ in just one point, a contradiction. This proves the
union and rank assertions. The last claim follows from
$|E\cap(F-\ell)|=1$ and Lemma~\ref{lem:two-intersection-types}.
\end{proof}

\begin{lemma}\label{supp:lem:central}
Suppose that $[\ell-1]$ does not support $\A$. If $\ell$ is odd, then
\[
 \emptyset\ne g^*(\A)=g_{(\ell+1)/2}^*(\A)\subseteq\Omega^1(\A).
\]
If $\ell$ is even, then $g^*(\A)=g_{\ell/2}^*(\A)\sqcup
g_{\ell/2+1}^*(\A)$, where
\[
 \emptyset\ne g_{\ell/2}^*(\A)\subseteq\Omega^2(\A),\qquad
 \emptyset\ne g_{\ell/2+1}^*(\A)\subseteq\Omega^0(\A).
\]
In the latter case there is a left-compressed intersecting family
$\A'$ supported on $[\ell-1]$ with $|\A'|=|\A|$ and
$|\A'\cup\B|=|\A\cup\B|$.
\end{lemma}

\begin{proof}
Since $[\ell-1]$ does not support $\A$, two $k$-sets with the
same trace on $[\ell-1]$ differ in membership. By increasingness
and \eqref{eq:deleted-endpoint}, $g^*(\A)\ne\emptyset$. Let $i$ be
the least integer with $g_i^*(\A)\ne\emptyset$. By
Lemma~\ref{supp:lem:critical}, the greatest rank is $\ell+1-i$.
In particular, $2i\le\ell+1$. We first show that $2i\ge\ell$.

Suppose that $2i<\ell$. By Lemma~\ref{supp:lem:forced},
\[
 g_i^*(\A)\subseteq\Omega^2(\A),\qquad
 g_{\ell+1-i}^*(\A)\subseteq\Omega_{\ell+1-i}^*(\A).
\]
Moreover,
\begin{equation}\label{eq:deleted-types}
 \Omega_{i+1}^{*\prime}(\A)\subseteq\Omega^2(\A),\qquad
 \Omega_{\ell+1-i}^{*\prime}(\A)\setminus g_{\ell+1-i}^{*\prime}(\A)
 \subseteq\Omega^1(\A)\cup\Omega^2(\A).
\end{equation}
Indeed, for $E\in\Omega_{i+1}^*(\A)$, the trace $E-\ell$ is feasible.
If it were absent, \eqref{eq:deleted-endpoint} would give a type-$0$
generator of rank $i+1\le(\ell+1)/2$. This contradicts Lemma~\ref{supp:lem:forced}. Hence
$E-\ell\in\Omega(\A)$, and the boundary condition and the rank
exclude types $0$ and $1$, respectively. The same
criterion gives the second inclusion. The relevant complementary
fibres are nonempty since $i\ge\ell+1-k$.

Starting from the same pair $(\A,\B)$, put
\begin{equation}\label{eq:exchange-one}
 \begin{aligned}
 \A_1&=\bigl(\A\setminus\mathcal D(g_{\ell+1-i}^*(\A))\bigr)
               \cup\mathcal D(g_i^{*\prime}(\A)),\\
 \A_2&=\bigl(\A\setminus\mathcal D(g_i^*(\A))\bigr)
               \cup\mathcal D(g_{\ell+1-i}^{*\prime}(\A)).
 \end{aligned}
\end{equation}
Both families are intersecting by Lemma~\ref{supp:lem:critical}.
It suffices to construct intersecting partners $\B_1,\B_2$ such that
at least one of the two unions is larger. For $h=1,2$, write
$\Delta_h=|\A_h\cup\B_h|-|\A\cup\B|$. We start each partner
with $\B\setminus\A$ so that the old union is counted without
multiplicity. Every member of $\B_h\setminus(\B\setminus\A)$
contains $\ell$ and
has a tail of size $k-\ell+i$ or $k-i$, both positive.
It therefore meets every exceptional member with complementary
index of size $k+1$, which contains the whole tail. It remains to
check the retained indices of types $0$ and $1$. A disjoint pair
would have complementary indices meeting in at most one point.

\proofcase{1}{2(i+1)<\ell+1}
Here $2(\ell-i)>\ell+1$, so the second family in
\eqref{eq:deleted-types} lies in $\Omega^2(\A)$. Put
\begin{equation}\label{eq:exchange-two}
 \begin{aligned}
 \B_1&=\bigl((\B\setminus\A)\setminus
 \overline{\mathcal D}(\Omega_{\ell+1-i}^*(\A))\bigr)
 \cup\overline{\mathcal D}(\Omega_{i+1}^{*\prime}(\A)),\\
 \B_2&=\bigl((\B\setminus\A)\setminus
 \overline{\mathcal D}(\Omega_{i+1}^*(\A))\bigr)
 \cup\overline{\mathcal D}(\Omega_{\ell+1-i}^{*\prime}(\A)).
 \end{aligned}
\end{equation}
By Lemma~\ref{supp:lem:boundary}, any old index of type $0$ or $1$
meeting a new index in at most one point has rank $\ell+1-i$ in
the first exchange and $i+1$ in the second. Neither rank admits
type $1$. The same lemma therefore puts the index in
$\Omega_{\ell+1-i}^*(\A)$ or $\Omega_{i+1}^*(\A)$, respectively,
so its full fibre has been removed.
Thus both partners are intersecting.

By Lemma~\ref{supp:lem:critical},
\[
 \mathcal D(g_i^{*\prime}(\A))=\overline{\mathcal D}(g_{\ell+1-i}^*(\A)),
 \qquad
 \mathcal D(g_i^*(\A))=\overline{\mathcal D}(g_{\ell+1-i}^{*\prime}(\A)).
\]
The first family of fibres passes from $\B\setminus\A$ to $\A_1$,
and the second passes from $\A$ to $\B_2$ in the other exchange.
These transfers do not change the union. Counting the remaining
fibres, using $\binom ab=\binom a{a-b}$, gives
\begin{align}
 \Delta_1&=\bigl(|\Omega_{i+1}^*(\A)|-
 |\Omega_{\ell+1-i}^{*\prime}(\A)\setminus g_{\ell+1-i}^{*\prime}(\A)|\bigr)
 \binom{n-\ell}{k-\ell+i}
 -|g_i^*(\A)|\binom{n-\ell}{k-\ell+i-1},\label{eq:gain-one}\\
 \Delta_2&=|g_i^*(\A)|\binom{n-\ell}{k-\ell+i}
 -\bigl(|\Omega_{i+1}^*(\A)|-
 |\Omega_{\ell+1-i}^{*\prime}(\A)\setminus g_{\ell+1-i}^{*\prime}(\A)|\bigr)
 \binom{n-\ell}{k-\ell+i+1}.\label{eq:gain-two}
\end{align}
Maximality gives $\Delta_1\le0$ and $\Delta_2\le0$.
Equations~\eqref{eq:gain-two} and \eqref{eq:gain-one} give the
lower and upper bounds, respectively, in
\[
 \frac{\binom{n-\ell}{k-\ell+i}}{\binom{n-\ell}{k-\ell+i+1}}
 \le\frac{|\Omega_{i+1}^*(\A)|-
 |\Omega_{\ell+1-i}^{*\prime}(\A)\setminus g_{\ell+1-i}^{*\prime}(\A)|}
 {|g_i^*(\A)|}
 \le\frac{\binom{n-\ell}{k-\ell+i-1}}{\binom{n-\ell}{k-\ell+i}}.
\]
Since $1\le k-\ell+i<n-\ell$, this contradicts strict log-concavity
of the binomial coefficients.

\proofcase{2}{2(i+1)=\ell+1}
Now $\ell=2i+1$. Some members of
$\Omega_{i+2}^{*\prime}(\A)\setminus g_{i+2}^{*\prime}(\A)$
may have type $1$. Put
\begin{equation}\label{eq:exchange-middle}
 \begin{aligned}
 \B_1&=\Bigl((\B\setminus\A)\setminus
 \overline{\mathcal D}\bigl(\{E\in\Omega_{i+2}^*(\A):
                  E-\ell\notin\Omega^1(\A)\}\bigr)\Bigr)
 \cup\overline{\mathcal D}(\Omega_{i+1}^{*\prime}(\A)),\\
 \B_2&=\bigl((\B\setminus\A)\setminus
 \overline{\mathcal D}(\Omega_{i+1}^*(\A))\bigr)
 \cup\widehat{\mathcal D}\bigl(\Omega_{i+1}^*(\A)
                  \cup\Omega_{i+2}^{*\prime}(\A)\bigr).
 \end{aligned}
\end{equation}
As in Case~1, Lemma~\ref{supp:lem:boundary} places every possible
conflicting index $F$ for $\B_1$ in $\Omega_{i+2}^*(\A)$, with
$F-\ell\notin\Omega^1(\A)$. Its fibre has therefore been removed.
For $\B_2$ the same lemma places every conflicting full index in
$\Omega_{i+1}^*(\A)$. These fibres are now partial, and all partial
fibres contain $n$.
Thus both families are intersecting.

Since $n-\ell=2(k-i)$, complementation pairs the middle-layer tails,
with exactly one tail in each pair containing $n$.
In the first exchange the fibres indexed by $E$ with
$E-\ell\in\Omega^1(\A)$ are retained. In the second exchange,
$\overline{\mathcal D}(g_{i+2}^{*\prime}(\A))=\mathcal D(g_i^*(\A))$,
so $\B_2$ recovers half of each fibre deleted from $\A$.
For indices in $\Omega_{i+1}^*(\A)$, $\B_2$ retains only the half
of each full fibre containing $n$. For indices in
$\Omega_{i+2}^{*\prime}(\A)\cap\Omega^2(\A)$, it adds that half
of each previously empty fibre.
The old partial fibres are unchanged.
Hence
\begingroup\small
\begin{align}
 \Delta_1&=\bigl(|\Omega_{i+1}^*(\A)|-
 |\Omega_{i+2}^{*\prime}(\A)\cap\Omega^2(\A)|\bigr)
 \binom{n-\ell}{k-\ell+i}
 -|g_i^*(\A)|\binom{n-\ell}{k-\ell+i-1},\label{eq:middle-gain-one}\\
 \Delta_2&=|g_i^*(\A)|\binom{n-\ell}{k-\ell+i}
 -\tfrac12\bigl(|g_i^*(\A)|+|\Omega_{i+1}^*(\A)|-
 |\Omega_{i+2}^{*\prime}(\A)\cap\Omega^2(\A)|\bigr)
 \binom{n-\ell}{k-\ell+i+1}.\label{eq:middle-gain-two}
\end{align}
\endgroup
Since $n-\ell=2(k-i)$, the conditions $\Delta_2\le0$ and $\Delta_1\le0$
in \eqref{eq:middle-gain-two} and \eqref{eq:middle-gain-one} yield
\[
 \frac{k-i-1}{k-i+1}
 \le\frac{|\Omega_{i+1}^*(\A)|-
 |\Omega_{i+2}^{*\prime}(\A)\cap\Omega^2(\A)|}{|g_i^*(\A)|}
 \le\frac{k-i-1}{k-i+2}.
\]
This is impossible since $\ell<2k-1$ implies $k-i\ge2$.

We have proved $\ell\le2i\le\ell+1$. If $2i=\ell+1$, the first
assertion follows from Lemma~\ref{supp:lem:forced}. If $2i=\ell$,
the only ranks are $i$ and $i+1$, of types $2$ and $0$, respectively.
Put
\[
 \A'=\bigl(\A\setminus\mathcal D(g_i^*(\A))\bigr)
                  \cup\mathcal D(g_{i+1}^{*\prime}(\A)).
\]
By Lemma~\ref{supp:lem:critical}, $\A'$ is intersecting.
The deleted and inserted fibres have equal total size since their
traces all have size $i$ and the two generator layers are paired.
The inserted family is
$\overline{\mathcal D}(g_i^*(\A))$, disjoint from $\A\cup\B$.
Thus $|\A'\cup\B|\ge|\A\cup\B|$, with equality by maximality.

For $S\subseteq[\ell-1]$ with both traces feasible,
\eqref{eq:deleted-endpoint} shows that the exchange makes the
decisions on $S$ and $S+\ell$ agree. It takes the old decision on
$S$ if $|S|<i$ and on $S+\ell$ otherwise. Thus $[\ell-1]$ supports
$\A'$. To see left-compression, observe that every inserted trace
$S$ has $S+\ell\in\Omega(\A)$, so every left shift of $S$ within
$[\ell-1]$ is accepted by the same rule. A shift of a retained
member into a deleted fibre cannot increase
the trace size, since then an old trace would be properly contained
in a deleted generator. It must therefore preserve rank $i$ and
the point $\ell$. On deleting $\ell$ from the two traces,
\eqref{eq:deleted-endpoint} would give a left shift from an accepted
trace to an absent one, which is impossible.
Finally, every proper extension of an inserted trace of size at most
$k$ belongs to $\Omega(\A)$ by shifting $\ell$ in $S+\ell$ and
using increasingness. This proves the claim.
\end{proof}

\begin{theorem}\label{weight}
For every oppositely compressed admissible pair $(\A,\B)$ we have
$\ell\le \rho$.
\end{theorem}

\begin{proof}
We first show that from any such pair we can reach an oppositely
compressed admissible pair satisfying
\begin{equation}\label{eq:terminal}
 \ell<2k-1,\qquad \rho>2,\qquad \ell\le \rho
\end{equation}
by finitely many replacements, each changing just one family and
preserving the maximum size of the union. We shall recover the
original pair in Section~\ref{finish}.

By the proof of Lemma~\ref{supp:lem:basic}, we obtain the first
two inequalities by maximizing $|\A|+|\B|$ first with $\B$ fixed
and then with the resulting $\A$ fixed. The second choice leaves
$\ell$ unchanged, so these two choices suffice.
If $\ell>\rho$, normalize $\B$ with $\A$ fixed, then normalize $\A$
with the new second family fixed, as in Lemma~\ref{norm:lem:canonical}.
By the observation following Lemma~\ref{norm:lem:canonical}, we may
extend each family in turn to maximality while retaining both
normalization rules and the original supporting intervals. If either
support shortens, use the new endpoints and continue only if the
intervals still overlap.

Suppose that neither endpoint changes, and write $(\A,\B)$ for the
resulting pair. If $\ell$ is even, Lemma~\ref{supp:lem:central}
allows us to shorten the left support while keeping $\B$ fixed.
Maximal extension preserves the shorter support. If $n-\rho$ is even,
reflection gives the same reduction on the right. Each repetition
strictly decreases $\ell+n-\rho$ and preserves the first two inequalities
in \eqref{eq:terminal}. It remains to exclude overlap when both
support lengths are odd. In this case Lemma~\ref{supp:lem:central}
and its reflection give
\[
 \emptyset\ne g^*(\A)=g_{(\ell+1)/2}^*(\A)\subseteq\Omega^1(\A),
 \qquad
 \emptyset\ne g^*(\B)=g_{(n-\rho+1)/2}^*(\B)\subseteq\Omega^1(\B).
\]
Here $g^*(\B)$ consists of the minimal generators containing $\rho+1$.

By reflection we may assume $\rho\ge n-\ell$. Write
$\ell=2a+1$ and $n-\ell=2q$, where $q\ge2$.
If $\ell=\rho+1$, take $E\in g^*(\A)$. As $E$ has type $1$ and
$[\ell,n]$ supports $\B$, every $q$-subset of $[\ell+1,n]$
containing $n$ belongs to $\Omega(\B)$. But the two generators
in a complementary pair of $g^*(\B)$ leave complementary $q$-sets
on deleting $\ell$. One contains $n$, contradicting
\eqref{eq:deleted-endpoint} for $\B$.

Hence $\ell>\rho+1$.
Fix $Q\in\binom{[\ell+1,n]}q$ with $n\in Q$. For every
$U\in\binom{[\ell-1]}a$ we claim that
\begin{equation}\label{g:pair}
 U\in g_{a+1}^{*\prime}(\A)
 \quad\Longleftrightarrow\quad
 U+Q\in\B\ \text{ and }\ ([\ell-1]\setminus U)+Q\in\B.
\end{equation}
The forward implication follows from the types of the paired
generators. Conversely, if both sets belong to $\B$, neither of
their trace fibres can be full, since we could then take
complementary tails. Thus both are partial.

We show that $U\notin\Omega(\A)$. Otherwise, for every $x\in U$
the section of $\B$ at $U-x$ is nonempty by right-compression
and full by normalization, since its tails have size $q+1$.
As $q+1\le2q-1$, it contains a member avoiding $n$. By
\eqref{eq:common-points} no such member can be common to both
families, so $U-x\notin\Omega(\A)$. Thus $U$ is an inclusion-minimal
trace. Moreover, $\overline{\mathcal D}(U)\cap\B=\emptyset$,
since otherwise this section of tail size $q-1$ would be full and
contain a member disjoint from $U+Q$. Replacing $\mathcal D(U)$
in $\A$ by $\overline{\mathcal D}(U)$ preserves intersection by
minimality of $U$ and increases the union by
\[
 \binom{2q}{q-1}-\tfrac12\binom{2q}q>0.
\]
This contradiction excludes $U$ and, by symmetry,
$[\ell-1]\setminus U$ from $\Omega(\A)$. Lemma~\ref{lem:duality}
and \eqref{eq:deleted-endpoint} now prove \eqref{g:pair}.

In particular, $g_{a+1}^{*\prime}(\A)$ is uniform on $[\rho]$,
since $\B$ is. Put
\[
 \mathcal S=\{U+x:U\in g_{a+1}^{*\prime}(\A),\ x\in[\rho]\setminus U\}.
\]
For $S=U+x\in\mathcal S$, put $W=[\ell-1]\setminus S$.
Left-compression of $U+\ell$ gives $S\in\Omega(\A)$.
By \eqref{g:pair}, both $U+Q$ and $W+x+Q$ belong to $\B$.
Uniformity on $[\rho]$ and right-compression give
\[
 W+y+Q\in\B\qquad(y\in S+\ell).
\]
In particular $W+\ell+Q\in\B$, while the same trace with the
complementary tail is disjoint from $U+Q$. Thus
$S\in\Omega^1(\A)\setminus g^*(\A)$.

If $F\in\Omega^1(\A)$ meets $S$ in at most one point, the two
ranks force $F=(W+y)+\ell$ for some $y\in S$. Since $F$ has
type $1$, $(S-y)+Q\in\B$. Together with $W+y+Q\in\B$,
\eqref{g:pair} gives $F\in g^*(\A)$. Hence $\mathcal S$ and
$\Omega^1(\A)\setminus g^*(\A)$ are cross-$2$-intersecting.

Let $\mathcal G=\{E\in g^*(\A):1\notin E\}$. Put
\[
 \begin{aligned}
 \A_1&=\bigl(\A\setminus\mathcal D(\mathcal G)\bigr)
                         \cup\overline{\mathcal D}(\mathcal G),\\
 \B_1&=\bigl((\B\setminus\A)\setminus\widehat{\mathcal D}(g^*(\A))\bigr)
                         \cup\overline{\mathcal D}(\mathcal S).
 \end{aligned}
\]
The new members of $\A_1$ all contain $1$ and meet every retained
member by minimality of the deleted generators. The members of
$\mathcal S$ are $(a+1)$-sets in $[2a]$, so they are $2$-intersecting.
They meet every old full index in at least two points by
Lemma~\ref{lem:two-intersection-types}. The cross-intersection
just proved and the same lemma give intersection in $\B_1$,
since the exceptional members with index size $k+1$ meet every
new tail. Complementary pairing gives $2|\mathcal G|=|g^*(\A)|$.
The full fibres added to $\A_1$ therefore have the same total size
as the partial fibres deleted from $\B\setminus\A$. Filling each
partial fibre indexed by $\mathcal S$ adds half a fibre, whence
\begin{equation}\label{eq:shadow-gain}
 |\A_1\cup\B_1|-|\A\cup\B|
 =\tfrac12\left(|\mathcal S|\binom{2q}q-
                   |g^*(\A)|\binom{2q}{q-1}\right).
\end{equation}

For fixed $U\setminus[\rho]$, put $d=|U\cap[\rho]|$. By uniformity all
$\binom{\rho}{d}$ choices on $[\rho]$ occur and give $\binom{\rho}{d+1}$ members
of $\mathcal S$. Distinct outside parts give disjoint contributions.
The ranks $d$ and $\rho-d$ occur equally often by complementation, and
\[
 \frac12\left(\frac{\rho-d}{d+1}+\frac{d}{\rho-d+1}\right)-\frac{\rho}{\rho+2}
 =\frac{(\rho+1)(\rho-2d)^2}{2(\rho+2)(d+1)(\rho-d+1)}\ge0.
\]
Equality holds precisely when $2d=\rho$. Thus
$|\mathcal S|\ge \rho|g^*(\A)|/(\rho+2)$.

If equality held, every $U\in g_{a+1}^{*\prime}(\A)$ would have
$\rho/2$ points in $[\rho]$. By complementation choose one missing
$\rho+1$, and take $x\in U\cap[\rho]$. By right-compression
$(U-x+(\rho+1))+Q\in\B$. The mate $([\ell-1]\setminus U)+Q$
belongs to $\B$ by \eqref{g:pair}. Its trace on $[\rho+1,n]$
contains $\rho+1$ and has size
\[
 a-\rho/2+q=(n-\rho-1)/2.
\]
This is one less than the rank of every member of $g^*(\B)$.
The trace obtained by deleting $\rho+1$ is feasible, since $x$ is
available for completion. If it were absent from $\Omega(\B)$,
the reflected form of \eqref{eq:deleted-endpoint} would make the
original trace a member of $g^*(\B)$, contradicting its size.
Thus $(([\ell-1]\setminus U)-(\rho+1)+x)+Q\in\B$.
By \eqref{g:pair}, $U-x+(\rho+1)\in g_{a+1}^{*\prime}(\A)$,
contrary to the equality condition. Consequently
\[
 |\mathcal S|>\frac{\rho}{\rho+2}|g^*(\A)|
 \ge\frac q{q+1}|g^*(\A)|.
\]
Since $\binom{2q}{q-1}/\binom{2q}q=q/(q+1)$,
\eqref{eq:shadow-gain} contradicts maximality. Thus each reduction
of overlapping supports decreases $\ell+n-\rho$, so the procedure
ends at a pair satisfying~\eqref{eq:terminal}.
\end{proof}

\section{Proof of Theorem~\ref{main}}\label{finish}

The reduction in Section~\ref{supports} gives an oppositely compressed
admissible pair satisfying \eqref{eq:terminal}. For such a pair,
$[\ell]$ and $[\ell+1,n]$ support $\A$ and $\B$, respectively.
We first prove that the two families are disjoint.

\begin{lemma}\label{lem:disjoint-original}
If an oppositely compressed admissible pair satisfies $\ell\le \rho$,
then $\A\cap\B=\varnothing$.
\end{lemma}

\begin{proof}
For this proof we may use any cut between the supports, writing
$[\ell]$ and $[\ell+1,n]$ for the two blocks and taking traces on them.
Let $u$ and $v$ be the minimum trace sizes of $\A$ on $[\ell]$
and of $\B$ on $[\ell+1,n]$, respectively. On these two supporting
intervals the trace families are increasing up to rank $k$,
intersecting and subject to Lemma~\ref{lem:duality}.

Neither trace family contains a singleton. Indeed, all members of
the corresponding family would contain its point. Among the $k$-sets
avoiding this point the other family takes at most one from each
complementary pair. The union would therefore omit at least
$\tfrac12\binom{2k}k$ sets, whereas \eqref{eq:model} with $x=2$
omits only $3\binom{2k-3}{k-2}<\tfrac12\binom{2k}k$ for $k\ge3$.

Suppose that $\A\cap\B\ne\varnothing$. A common member gives
$u+v\le k$. We may assume $k-u\ge n-\ell-v$. Indeed, at least
one of
\[
 k-u\ge n-\ell-v,\qquad k-v\ge\ell-u
\]
holds, since $n=2k+1$ and the quantities are integers. In the
second case we may reverse the order and interchange the families,
using $n-\ell$ as the new cut.

Put $m=n-\ell$ and $j=\max\{1,m-k+u\}$. Since
$k-u\ge\max\{v,m-v\}$ and $v\ge2$, we have $j\le v$ and $2j\le m$.
Choose $E\in\Omega(\A)$ of size $k-m+j$. Indeed, $k-u\le m$,
so this size is $u$ unless $k-u=m$, when it is $u+1$.
In the latter case $u+1\le\min\{\ell,k\}$ and increasingness applies.

Delete from $\A$ all members whose trace on $[\ell]$ is contained
in $E$ and add $\overline{\mathcal D}(E)$. The resulting family
$\A_1$ is intersecting, since every retained trace meets
$[\ell]\setminus E$ and $|[\ell]\setminus E|=k+1-j>0$.
All added sets lie outside $\A$, and their tails have size
$j-1<v$, so they also lie outside $\B$.

Every deleted set with trace properly contained in $E$ has more
than $m-j$ tail points. Its complementary tail has size less
than $j\le v$, so Lemma~\ref{lem:duality} on $[\ell+1,n]$ puts
the deleted set in $\B$. For trace $E$ itself, the same lemma
pairs the deleted members outside $\B$ bijectively with the
$j$-element traces of $\B$ on $[\ell+1,n]$. Consequently
\[
 |\A_1\cup\B|-|\A\cup\B|
 =\binom m{j-1}-\left|\bigl(\B|_{[\ell+1,n]}\bigr)
                         \cap\binom{[\ell+1,n]}j\right|.
\]
For $j=1$ the second term is zero. For $j\ge2$ it is at most
$\binom{m-1}{j-1}<\binom m{j-1}$ by the Erd\H{o}s--Ko--Rado
theorem, since $2j\le m$. Both cases contradict maximality.
\end{proof}

\begin{proof}[Upper bound in Theorem~\ref{main}]
Take a pair satisfying \eqref{eq:terminal}. Keep $\A$ fixed and
normalize $\B$ to $\B'$ by
\eqref{eq:first-normalization}. Since $s=\ell$, the first step of
Lemma~\ref{norm:lem:canonical} gives a right-compressed intersecting
family $\B'$ supported on $[\ell+1,n]$ with
$|\A\cup\B'|=|\A\cup\B|$. Every member of $\B'$ has the same
trace on $[\ell]$ as some member of $\B$, since empty sections
remain empty. Membership in $\A$ depends only on this trace.
Since $\A\cap\B=\emptyset$ by Lemma~\ref{lem:disjoint-original}
and the union size is unchanged, we obtain
\[
 \A\cap\B'=\emptyset,\qquad |\B'|=|\B|.
\]
By the singleton argument in that lemma, $\ell\ge2$.
Since $\A$ is unchanged, $[\ell-1]$ still does not support $\A$.
In both cases below the types $\Omega^a(\A)$ are taken relative to $\B'$.

\proofcase{1}{\ell=2y+1}
Put $x=k-y$, so $n-\ell=2x$. By Lemma~\ref{supp:lem:central}
applied to $(\A,\B')$,
\[
 \emptyset\ne g^*(\A)=g_{y+1}^*(\A)\subseteq\Omega^1(\A).
\]
Choose $E\in g_{y+1}^*(\A)$. Since $E$ has type $1$,
$\overline{\mathcal D}(E)\cap\B'=\widehat{\mathcal D}(E)$ by
\eqref{eq:first-normalization}. As $|[\ell]\setminus E|=y$ and
$k-y=x$, this means that
\[
 ([\ell]\setminus E)+T\in\B'
 \quad\Longleftrightarrow\quad n\in T
 \qquad\bigl(T\in\tbinom{[\ell+1,n]}x\bigr).
\]
By uniformity of $\B'$ on $[\ell]$, it follows that
\[
 D+T\in\B'\quad\Longleftrightarrow\quad n\in T
 \qquad\bigl(D\in\tbinom{[\ell]}y,\ T\in\tbinom{[\ell+1,n]}x\bigr).
\]
Thus the traces of size $x$ on $[\ell+1,n]$ are precisely those
containing $n$. Since $y\ge1$, we have $x+1\le k$, so increasingness
gives a trace of size $x+1$.
Lemma~\ref{norm:lem:canonical}\textup{(ii)} then gives the whole
layer, and increasingness gives every higher feasible layer.
A trace of size less than $x$ would be disjoint from an
$(x+1)$-trace. Thus
\[
 \B'=\{K\in\tbinom{[n]}k: |K\cap[\ell+1,n]|>x
 \ \text{or}\ (|K\cap[\ell+1,n]|=x\ \text{and}\ n\in K)\}.
\]
If $\A$ had a trace of size at most $y$ on $[\ell]$, it would
have one of size $y$ by increasingness. Completing it by any
$x$-set of $[\ell+1,n]$ containing $n$ would give a member of
$\A\cap\B'$. Thus no trace of size at most $y$ occurs. For each feasible
trace of size at least $y+1$, its complement has size at most $y$,
so Lemma~\ref{lem:duality} gives
\[
 \A=\{K\in\tbinom{[n]}k: |K\cap[\ell]|\ge y+1\}.
\]
Returning to $\B$, disjointness from $\A$ excludes every trace
of size less than $x$ on $[\ell+1,n]$. By the reflected form of
Lemma~\ref{lem:duality} on this support, $\B$ takes all feasible
traces of size greater than $x$ and exactly one trace from each
complementary pair of $x$-sets. This is the majority pair in \eqref{eq:model} with
$\A$ on the odd block $[\ell]$.

\proofcase{2}{\ell=2x}
Put $y=k-x$, so $n-\ell=2y+1$. By Lemma~\ref{supp:lem:central}
applied to $(\A,\B')$, we have
$g^*(\A)=g_x^*(\A)\sqcup g_{x+1}^*(\A)$, where
\[
 \emptyset\ne g_x^*(\A)\subseteq\Omega^2(\A),\qquad
 \emptyset\ne g_{x+1}^*(\A)\subseteq\Omega^0(\A).
\]
Choose $E\in g_{x+1}^*(\A)$. Since $E$ has type $0$,
$\overline{\mathcal D}(E)\subseteq\B'$ by \eqref{eq:typeone-rank}.
As $|[\ell]\setminus E|=x-1$ and $k-(x-1)=y+1$, this means that
\[
 ([\ell]\setminus E)+T\in\B'
 \qquad\bigl(T\in\tbinom{[\ell+1,n]}{y+1}\bigr).
\]
By uniformity of $\B'$ on $[\ell]$, it follows that
\[
 D+T\in\B'
 \qquad\bigl(D\in\tbinom{[\ell]}{x-1},\ T\in\tbinom{[\ell+1,n]}{y+1}\bigr).
\]
Thus every $(y+1)$-set on $[\ell+1,n]$ is a trace of $\B'$.
Increasingness gives all higher feasible layers. A trace of size
at most $y$ would be disjoint from some $(y+1)$-trace, since
$n-\ell=2y+1$. Hence
\[
 \B'=\{K\in\tbinom{[n]}k: |K\cap[\ell+1,n]|\ge y+1\}.
\]
Every completion of a trace of size less than $x$ on $[\ell]$
belongs to $\B'$, so no such trace occurs in $\A$.
By Lemma~\ref{lem:duality}, all feasible traces of size greater
than $x$ occur, and exactly one of each complementary pair of
$x$-sets occurs. Thus
\[
 \A=\{K\in\tbinom{[n]}k: |K\cap[\ell]|>x\}
     \ \cup\ \left(\mathcal H\times\binom{[\ell+1,n]}y\right),
\]
where $\mathcal H=\Omega(\A)\cap\binom{[\ell]}x$.
If $\B$ had a trace of size at
most $y$ on $[\ell+1,n]$, it would have one of size $y$.
Completing it by a member of $\mathcal H$ would contradict
Lemma~\ref{lem:disjoint-original}. Thus $\B\subseteq\B'$, and
$|\B|=|\B'|$ gives $\B=\B'$. This is again a majority pair,
now with $\B$ on the odd block $[\ell+1,n]$.

In both cases the number of omitted vertices is
\[
 \tfrac12\binom{2x}x\binom{2y+1}y
 =\binom{2x-1}{x-1}\binom{2y+1}y,\qquad (x-1)+y=k-1.
\]
Since
\[
 \frac{\binom{2j+3}{j+1}}{\binom{2j+1}j}
 =4-\frac2{j+2}
\]
is strictly increasing, transferring one unit from the larger of
$x-1,y$ to the smaller strictly decreases the product whenever
they differ by at least two. The minimum occurs precisely when
$|(x-1)-y|\le1$. Writing $p=2x$ for the size of the even block,
we have $p=2k+1-\ell$ in Case~1 and $p=\ell$ in Case~2.
Since $x+y=k$, the minimum condition is equivalent to
$|p-(k+1)|\le1$. Thus $p=k+1$ for odd $k$ and $p\in\{k,k+2\}$
for even $k$. Every such choice is realized by \eqref{eq:model},
so a pair with maximum union must attain this minimum. This proves
\eqref{eq:main}, with equality for each of these constructions.
\end{proof}

Call a majority pair \emph{optimal} if $|(x-1)-y|\le1$. We have
determined both families of every pair satisfying \eqref{eq:terminal},
including the second family before normalization. To reverse the
replacements in Section~\ref{supports}, we first determine the
possible partners of either family in an optimal majority pair.

For the rest of this section, relabel the blocks as in \eqref{eq:model}
and write $\A'$ for the family on the even block $[\ell+1,n]$ and
$\B'$ for the strict majority family on $[\ell]$, where $\ell=2y+1$.
Since $k\ge3$, optimality gives $x\ge2$ and $y\ge1$.
Both families are maximal intersecting. Indeed, a $k$-set
outside $\B'$ leaves at least $y+1$ unused points of $[\ell]$,
which can be completed disjointly from it. A $k$-set outside
$\A'$ either leaves at least $x+1$ unused points of
$[\ell+1,n]$ or has an unchosen $x$-trace. In the latter case its
complementary $x$-trace belongs to $\mathcal H$ and can be completed
with $y$ unused points of $[\ell]$.

\begin{lemma}\label{fixedmajority}
Let $\A,\B$ be intersecting families with maximum union.
If $\A$ is one of the families in an optimal majority pair, then
$(\A,\B)$ is an optimal majority pair.
\end{lemma}

\begin{proof}
The family $\B\setminus\A$ is a largest intersecting family
disjoint from $\A$. First suppose $\A=\B'$. Every $k$-set
outside $\A$ has at least $x$ points in $[\ell+1,n]$, and those with
more than $x$ meet all such sets. They must belong to $\B\setminus\A$.
The remaining members of $\B\setminus\A$ must therefore form a
maximum intersecting family in
$\binom{[\ell+1,n]}x\times\binom{[\ell]}y$.
By Corollary~\ref{cor:product}, they form
$\mathcal H\times\binom{[\ell]}y$, where $\mathcal H$ contains
exactly one member of each complementary pair in $\binom{[\ell+1,n]}x$.
Thus $\B\setminus\A$ has the form of $\A'$ in \eqref{eq:model},
possibly with a different choice of $\mathcal H$.

Now suppose $\A=\A'$. Every $k$-set outside $\A$ takes at
least $y$ points of $[\ell]$, and those taking at least $y+2$ meet
all the others. Hence all of these belong to $\B\setminus\A$.
For each $S\in\binom{[\ell]}y$, the two remaining sections with
complementary traces on $[\ell]$ are
\[
 \{S+([\ell+1,n]\setminus T):T\in\mathcal H\},\qquad
 \{([\ell]\setminus S)+U:U\in\tbinom{[\ell+1,n]}{x-1}\}.
\]
Two sets of the first kind meet, since $\mathcal H$ contains
no complementary pair. Two of the second kind meet in $[\ell]$.
Across the two kinds, disjointness occurs precisely for the same
$S$ and $U\subset T$. If $\mathcal J\subseteq\mathcal H$ indexes
the chosen sets of the first kind for a fixed $S$, the forbidden
indices of the second kind form the lower shadow
$\partial\mathcal J=\{U:|U|=x-1,\ U\subset T\text{ for some }T\in\mathcal J\}$.
The contribution of these sections is at most
\[
 \binom{2x}{x-1}+|\mathcal J|-|\partial\mathcal J|.
\]
For $\mathcal J\ne\emptyset$, write $|\mathcal J|=\binom{\xi}{x}$
with $x\le\xi\le2x-1$, since $|\mathcal H|=\binom{2x-1}x$.
The Lov\'asz form of the Kruskal--Katona theorem and its equality
case~\cite[p.~1686]{Keevash} give
\[
 |\partial\mathcal J|\ge\binom{\xi}{x-1}
 =|\mathcal J|\frac{x}{\xi-x+1}\ge|\mathcal J|.
\]
Taking all sets of the second kind attains the upper bound
$\binom{2x}{x-1}$ for every $S$ simultaneously. Thus $\B\setminus\A$ must attain the bound for each
$S$. If $\B\setminus\A\ne\B'$, equality holds throughout for
some nonempty $\mathcal J$. In this case
$\xi=2x-1$, so $|\mathcal J|=|\mathcal H|$ and hence
$\mathcal J=\mathcal H$. The equality case of the Lov\'asz form of
the Kruskal--Katona theorem gives
$\mathcal H=\binom{[\ell+1,n]\setminus\{z\}}{x}$
for some $z\in[\ell+1,n]$. Thus $\A$ consists precisely of the
$k$-sets taking a strict majority of $[\ell+1,n]\setminus\{z\}$.
The first case applies with this odd block and the even block
$[\ell]+z$. This interchanges $x-1$ and $y$ and preserves optimality.

In each case $\B\setminus\A$ is maximal intersecting. Since $\B$ is
intersecting, $\B=\B\setminus\A$, as required.
\end{proof}

\begin{proof}[Completion of the proof of Theorem~\ref{weight}]
Start with any oppositely compressed admissible pair. The reduction
in Section~\ref{supports} gives a finite sequence ending at a pair
satisfying \eqref{eq:terminal}. The proof of the upper bound shows
that this last pair is an optimal majority pair. At each step only
one family changed and the union remained maximum. Applying
Lemma~\ref{fixedmajority} backwards, interchanging the two families
when necessary, shows that the original pair is itself an optimal
majority pair.

Return to the original ordering, with $\ell$ and $\rho$ the support
endpoints of the starting pair. Suppose $\B$ consists of the
$k$-sets taking a strict majority of an odd block $I$ of size $2y+1$.
If $i\in I$, $j\notin I$ and $i<j$, take $i$, another $y$ points
of $I$ and $x-1$ points outside $I$ avoiding $j$. The resulting
set belongs to $\B$, but replacing $i$ by $j$ takes it out of
$\B$, contrary to right-compression. Thus $I=[2x+1,n]$.
Since $[2x]$ supports $\A$ and $I$ supports $\B$, we have
$\ell\le2x\le \rho$. If $\A$ takes the strict majority on the odd
block, reflection gives $\ell\le2y+1\le \rho$. Both block sizes are
at most $2k-2$, so all three inequalities in \eqref{eq:terminal}
hold for the starting pair.
\end{proof}

\begin{lemma}\label{undo}
Let $\A,\B$ be intersecting families with maximum union. If
$(s_{ij}(\A),s_{ji}(\B))$ is an optimal majority pair for some
distinct $i,j$, then so is $(\A,\B)$.
\end{lemma}

\begin{proof}
The shifts preserve the individual cardinalities and, by Lemma~\ref{abs}
and maximality, the size of the union. Since the shifted families are
disjoint, $\A\cap\B=\emptyset$. For each
$D\in\binom{[n]\setminus\{i,j\}}{k-1}$, the number of members of
$\{D+i,D+j\}$ in each family is unchanged.

Interchange the families and the indices $i,j$ simultaneously if
necessary. Relabel the ground set, carrying $i,j$ along with the
families, so that $s_{ij}(\A)=\B'$ and $s_{ji}(\B)=\A'$
as in \eqref{eq:model}, with $\ell=2y+1$. If $i,j$ lie in the
same block, $\B'$ contains both $D+i$ and $D+j$ or neither for
every $D$. Thus $\A=\B'$, and Lemma~\ref{fixedmajority}
applies.

If $j\in[\ell]$ and $i\in[\ell+1,n]$, choose $D$ with $y$ points
of $[\ell]-j$ and $x-1$ points of $[\ell+1,n]-i$. Then
$D+j\in s_{ij}(\A)$ but $D+i\notin s_{ij}(\A)$, which is impossible.
We may therefore relabel within the blocks so that
$i=\ell$ and $j=\ell+1$. Exactly one of $D+i,D+j$ belongs to
$s_{ij}(\A)$ precisely when
\[
 D=S+W,\qquad S\in\binom{[\ell-1]}y,\qquad
 W\in\binom{[\ell+2,n]}{x-1}.
\]
For such a pair let $e(S,W)\in\{i,j\}$ be the unique point with
$S+W+e(S,W)\in\A$. Disjoint $(k-1)$-sets of this form must have
the same choice, since $\A$ is intersecting.

Fix $S$. If $W_1,W_2$ differ by one point, the set
$([\ell-1]\setminus S)+([\ell+2,n]\setminus(W_1\cup W_2))$
has the same form and is disjoint from both $S+W_1$ and $S+W_2$.
Successive one-point exchanges show that $e(S,W)$ is independent
of $W$. Write it as $e(S)$.

If $j$ belongs to no member of $\mathcal H$, then
$\mathcal H=\binom{[\ell+2,n]}x$ by cardinality. Hence
$s_{ji}(\B)$ consists of the $k$-sets taking a strict majority of
$[\ell+2,n]$. It is invariant under interchanging $i,j$, so
$\B=s_{ji}(\B)$ and Lemma~\ref{fixedmajority} applies.

Otherwise fix $W\in\binom{[\ell+2,n]}{x-1}$ with $W+j\in\mathcal H$.
For every $S\in\binom{[\ell-1]}y$, exactly one extension of $S+W$
by $i$ or $j$ belongs to each shifted family. Thus each original family also contains exactly one such extension,
and their choices are opposite since $\A\cap\B=\emptyset$.
For $S_1,S_2$ differing by one point, the $(k-1)$-set
\[
 D'=([\ell-1]\setminus(S_1\cup S_2))+([\ell+2,n]\setminus W)
\]
is disjoint from both $S_1+W$ and $S_2+W$. Of its two extensions,
only $D'+j$ lies in $s_{ji}(\B)$. Indeed, $D'+j$ has $x+1$ points
in $[\ell+1,n]$, whereas $D'+i$ has the unchosen trace
$[\ell+2,n]\setminus W$, complementary to $W+j$.
Thus $\B$ contains exactly one extension of $D'$. Intersection
in $\B$ forces its choices at $D'$, $S_1+W$ and $S_2+W$ to agree.
It follows that $e(S_1)=e(S_2)$. Successive one-point exchanges
now show that $e(S)$ is constant.

All other pairs contain either two members of $\A$ or none, and
the shift fixes sets containing both or neither of $i,j$. Thus
$\A$ takes a strict majority on $[\ell]$ or on $[\ell-1]+(\ell+1)$.
In either case Lemma~\ref{fixedmajority} gives the result, using
the transposition of $i,j$ in the second case.
\end{proof}

\begin{proof}[Equality in Theorem~\ref{main}]
Write a maximum $2$-independent set as the union of two intersecting
families. Apply opposite shifts and then extend each family in turn
as in Section~\ref{normalization}. The resulting oppositely compressed
admissible pair is an optimal majority pair by the completion of
the proof of Theorem~\ref{weight}. The maximal extensions added
no sets, since any added set would belong to both families, which
are disjoint. Applying Lemma~\ref{undo} in reverse order shows
that the original pair is an optimal majority pair as well.

Consequently every maximum union is, up to relabelling,
$\A\cup\B$ in \eqref{eq:model} with $|(x-1)-y|\le1$.
Its complement is $\overline{\mathcal I}$. As $\mathcal H$ varies,
$\binom{[\ell+1,n]}x\setminus\mathcal H$ also ranges over all choices
of one set from each complementary pair. By
Corollary~\ref{cor:product} with $x=p/2$ and $y=k-p/2$, the omitted
families are therefore precisely the maximum intersecting families
in the product of Theorem~\ref{main}, up to relabelling.
\end{proof}

\section{Constructions and further questions on $r$-independent sets}\label{sec:more-colours}

Theorem~1.1 determines $\alpha_2(K_{2k+1:k})$
and characterizes all maximum $2$-independent sets.
Motivated by the extremal structures described above,
we consider the following construction for general $r$.

For $n\ge 2k+r$, partition $[n]$ into $r$ nonempty
blocks $S_1,\ldots,S_r$. For each $i$, put $m_i=|S_i|$,
choose $z_i\in S_i$ and fix an integer
$1\le h_i\le\lfloor(m_i+1)/2\rfloor$. Define
\[
\mathcal A_i=
\left\{K\in\binom{[n]}{k}:
|K\cap S_i|\ge m_i-h_i+1
\text{ or }
(z_i\in K,\ |K\cap S_i|\ge h_i)\right\}.
\]
Any two members of $\mathcal A_i$ either contain $z_i$
or have traces on $S_i$ whose sizes sum to at least
$m_i+1$. Thus each $\mathcal A_i$ is intersecting,
and $\bigcup_{i=1}^r\mathcal A_i$ is an
$r$-independent set in $K_{n:k}$.

This leads to the following conjecture.

\medskip
\noindent
\textbf{Conjecture A.}
\textit{For $r\ge2$ and $n\ge2k+r$, every maximum
	$r$-independent set in $K_{n:k}$ is of the form
	$\bigcup_{i=1}^r\mathcal A_i$ for some choice of
	the blocks and parameters.}

\medskip

By Lov\'asz's theorem, $n=2k+r-1$ is the smallest
value of $n$ for which $K_{n:k}$ is not
$r$-colourable. At this threshold, we propose
the following structural conjecture.

\medskip
\noindent
\textbf{Conjecture B.}
\textit{Let $r\ge2$ and $k\ge1$.
	Let $a_1,\ldots,a_r$ be nonnegative integers with
	sum $k-1$ that differ by at most one.
	Partition $[2k+r-1]$ into blocks $S_1,\ldots,S_r$
	such that
	\[
	|S_1|=2a_1+2,\qquad
	|S_i|=2a_i+1\quad(2\le i\le r).
	\]
	Let $\mathcal H\subseteq\binom{S_1}{a_1+1}$
	contain exactly one set from each complementary
	pair $\{T,S_1\setminus T\}$, and define
	\[
	\begin{aligned}
		\mathcal A_1={}&
		\left\{K\in\binom{[2k+r-1]}{k}:
		|K\cap S_1|\ge a_1+2\right\}
		\cup
		\left\{K\in\binom{[2k+r-1]}{k}:
		K\cap S_1\in\mathcal H\right\},\\
		\mathcal A_i={}&
		\left\{K\in\binom{[2k+r-1]}{k}:
		|K\cap S_i|\ge a_i+1\right\},
		\qquad 2\le i\le r.
	\end{aligned}
	\]
	Then every maximum $r$-independent set in
	$K_{2k+r-1:k}$ is of the form
	$\bigcup_{i=1}^r\mathcal A_i$ for some such choice
	of the integers, blocks and $\mathcal H$.
	Moreover,
	\[
	\alpha_r(K_{2k+r-1:k})
	=
	\binom{2k+r-1}{k}
	-\prod_{i=1}^r\binom{2a_i+1}{a_i}.
	\]}

\medskip

Indeed, the sets omitted by
$\bigcup_{i=1}^r\mathcal A_i$ are precisely those
taking $a_1+1$ points from $S_1$ and $a_i$ points
from $S_i$ for $2\le i\le r$, with their traces
on $S_1$ lying outside $\mathcal H$.
Their number is
\[
\frac12\binom{2a_1+2}{a_1+1}
\prod_{i=2}^r\binom{2a_i+1}{a_i}
=
\prod_{i=1}^r\binom{2a_i+1}{a_i}.
\]
As in the proof of Theorem~1.1, this product
is minimized when the $a_i$ differ by at most one.
Theorem~1.1 establishes Conjecture B for $r=2$.

The two conjectures  above are closely related to the
Erd\H{o}s matching conjecture.
Taking $h_i=1$ for every $i$ in the first
construction gives the union of $r$ distinct stars.
By (1), whenever this construction attains
$M(n,k,r)$, it also attains $\alpha_r(K_{n:k})$.
A characterization of the extremal families for
the matching problem may then yield the corresponding
characterization for the $r$-independent set problem.
However, when the second construction in the
Erd\H{o}s matching conjecture is larger, the two
problems behave differently, since this construction
cannot be covered by $r$ intersecting families
for $k,r\ge2$, as noted in the introduction.

A common challenge in the Erd\H{o}s matching
conjecture and the two conjectures is to develop a structural approach that
works throughout the respective conjectured
parameter ranges, without additional threshold
assumptions, and establishes that every extremal
family has one of the proposed structures.
In the matching problem, one must control arbitrary
families with bounded matching number, whereas in
the $r$-independent set problem, one must control
the interactions among the intersecting families
and their effects on the size of the union.

For the $2$-independent set problem, the combination of
opposite shifts and generator exchanges developed in this
paper may also be useful for general $n>2k+1$.
However, extending this approach to $r\geq3$ presents
a new difficulty. While two intersecting families can
be compressed in opposite directions without decreasing
the size of their union, it is unclear how to choose
and coordinate the compression directions for three
or more intersecting families while maintaining this
property. New compression techniques may therefore
be needed to extend our approach to general $r$.

\section*{Acknowledgements}
The author thanks Professor Xuding Zhu for bringing this problem
to his attention in 2011 and Professor Jun Wang for many helpful
suggestions and insightful discussions during the course of this research.

\section*{Conflict of interest}
The author declares that he has no conflict of interest.

\end{document}